\documentclass[14pt, draft]{article}
\usepackage[cp1251]{inputenc}
\usepackage[ukrainian, russian, english]{babel}

\usepackage{ amsfonts, amssymb}
\usepackage{amsmath}
\usepackage{amsthm}

\usepackage{url}

\theoremstyle{definition}

\begin{document}

\selectlanguage{english} \thispagestyle{empty}
 \pagestyle{myheadings}              

\pagestyle{myheadings}              

UDC 517.5 \vskip 3mm

\noindent {\bf Anatoly Serdyuk} (Institute of Mathematics NAS of
Ukraine, Kyiv) \\

{\bf Best approximations of classes of convolutions generated by linear combinations of analytic kernels with synchronized phase shifts}

 \vskip 5mm 

 \selectlanguage{english}
It is established that every nontrivial linear combination
of analytic kernels
$
\Psi_{\beta}^{(i)}(t)
=
\sum_{k=1}^{\infty}
\psi_i(k)
\cos\left(kt-\frac{\beta\pi}{2}\right),
\qquad
\bigl(\psi_i(k)>0\bigr),
\quad
\beta\in\mathbb{R},
\quad
i=\overline{1,m},
$
$m\in\mathbb{N}$,
with synchronized phase shifts $\frac{\beta\pi}{2}$,
whose coefficients $\psi_i(k)$ satisfy the
D'Alembert conditions $\mathcal{D}_{q_i}$
with distinct parameters $q_i\in(0,1)$
(that is,
$
\lim_{k\to\infty}
\frac{\psi_i(k+1)}{\psi_i(k)}
=
q_i,
$
$
q_i\in(0,1),
$
$
q_i\ne q_j
$
$
\text{for } i\ne j,
$
$
i,j=\overline{1,m},
$)
satisfies the Nagy condition $N_n^{*}$
for all integers $n$ starting from a certain
index $n_0$, which can be explicitly determined
in terms of the parameters of such linear combinations.

As a consequence, for $n\geq n_0$,
the exact values of the best approximations
in the mean of such linear combinations
by trigonometric polynomials of degree
not exceeding $n-1$ are obtained.
Moreover, the exact values of the best
approximations in the metrics of the spaces
$C$ and $L$ are calculated for the classes
of functions generated by convolutions
of the above linear combinations with functions
belonging to the unit balls of the spaces
$C$ and $L$, respectively.



\selectlanguage{english}

\newpage

\section{Definitions, statement of the problem and history of its solution}

Denote by $C$ the space of continuous $2\pi$-periodic
functions $\varphi$ with the norm
\[
\|\varphi\|_C=\max_t|\varphi(t)|,
\]
$L=L_1$ --- the space of $2\pi$-periodic functions $\varphi$ summable on $(0,2\pi)$
with the norm
\[
\|\varphi\|_L=\|\varphi\|_1
=\int_0^{2\pi}|\varphi(t)|\,dt,
\]
$L_\infty$ --- the space of measurable and essentially bounded
$2\pi$-periodic functions $\varphi$ with the norm
\[
\|\varphi\|_{L_\infty}
=\|\varphi\|_\infty
=\operatorname*{ess\,sup}_t|\varphi(t)|.
\]

For any function $f\in C$ the quantity
\begin{equation}
E_n(f)_C
=
\inf_{t_{n-1}\in\mathcal{T}_{2n-1}}
\|f-t_{n-1}\|_C
\label{eq:1}
\end{equation}
in which the infimum is taken over the set $\mathcal{T}_{2n-1}$ 
of all trigonometric polynomials $t_{n-1}$ of degree not exceeding
$n-1$, $n\in\mathbb{N}$,
$
t_{n-1}(x)
=
\frac{a_0}{2}
+
\sum_{k=1}^{n-1}
\left(a_k\cos kx+b_k\sin kx\right),
$
 $a_k,b_k\in\mathbb{R}$,
is called the best uniform approximation of the function $f$.
Similarly, for any function $f\in L$ the quantity
\begin{equation}
E_n(f)_L
=
\inf_{t_{n-1}\in\mathcal{T}_{2n-1}}
\|f-t_{n-1}\|_1
\label{eq:2}
\end{equation}
is called the best approximation in the mean of the function $f$.

By $K*\mathfrak{M}$, where $K$ is a fixed kernel from $L$,
and $\mathfrak{M}$ is a fixed subset of $L$, we
denote the set of functions $f\in L$ that can be represented as
the convolution of some function $\varphi\in\mathfrak{M}$ with the kernel $K$,
that is, in the form
\begin{equation}
f(x)
=
\frac{a_0}{2}
+
\frac{1}{\pi}
\int_0^{2\pi}\varphi(x-t)K(t)\,dt
=
\frac{a_0}{2}+(\varphi*K)(x),
\qquad \varphi\in\mathfrak{M}, \qquad
a_{0}\in\mathbb{R}.
\label{eq:3}
\end{equation}

Within the framework of this paper, the role of $\mathfrak{M}$ will be played by the sets
\[
U_\infty^0
=
\left\{
\varphi\in L_\infty:
\|\varphi\|_\infty\leq1,\quad
\int_0^{2\pi}\varphi(t)\,dt=0
\right\}
\]
and
\[
U_1^0
=
\left\{
\varphi\in L_1:
\|\varphi\|_1\leq1,\quad
\int_0^{2\pi}\varphi(t)\,dt=0
\right\},
\]
and the role of the generating kernels $K$ will be played by nontrivial linear combinations
 \begin{equation}
  K(t)=\Psi_{m,\beta}^{\bar{\alpha}}(t) := \sum_{i=1}^{m}\alpha_i\Psi_\beta^{(i)}(t), \quad \alpha_i\in\mathbb{R}, \quad \sum_{i=1}^{m}\alpha_i^2>0, \label{eq:4} 
 \end{equation}
  that are generated by finite sets of kernels $\Psi_\beta^{(i)}(t)$, $i=\overline{1,m}$, with the synchronized phase shift $\frac{\beta\pi}{2}$ 
   \begin{equation} 
   \Psi_\beta^{(i)}(t)=
\sum_{k=1}^{\infty} \psi_i(k)\cos\left(kt-\frac{\beta\pi}{2}\right), \quad \beta\in\mathbb{R}, \quad \psi_i(k)>0, \quad i=\overline{1,m}, \label{eq:5}
 \end{equation}
 \begin{equation} \sum_{k=1}^{\infty}\psi_i(k)<\infty, \quad i=\overline{1,m}. \label{eq:6}
  \end{equation}

Condition \eqref{eq:6} guarantees the continuity on the entire real
axis of each of the kernels $\Psi_{\beta}^{(i)}(t)$ of the form \eqref{eq:5}, and hence
of any of their linear combinations of the form \eqref{eq:4}.

Within the framework of this paper, more stringent conditions than
\eqref{eq:6} are imposed on the sequences $\psi_i(k)$, 
namely, the D'Alembert conditions $\mathcal{D}_{q_i}, q_i\in(0,1): $
\begin{equation}
\lim_{k\to\infty}
\frac{\psi_i(k+1)}{\psi_i(k)}
=
q_i,
\qquad q_i\in(0,1).
\label{eq:7}
\end{equation}

The fact that $\psi_i=\psi_i(k)>0 $ satisfies the D'Alembert condition \eqref{eq:7} will be written as
$
\psi_i\in\mathcal{D}_{q_i}.$

As follows from  \cite[Ch.~5]{ref_1}, if the inclusions
$\psi_i\in\mathcal{D}_{q_i}$, $q_i\in(0,1)$,
$i=\overline{1,m}$, hold, then the convolutions
$
\left(\Psi_{\beta}^{(i)}*\varphi\right)(x)$,
$ \varphi\in L,
$
consist of $2\pi$-periodic functions that admit analytic continuation to the strips 
$
|\operatorname{Im}z|<\ln\frac1{q_i}
$
of the complex plane,
and therefore the convolution classes
$K* U^{0}_{\infty}=\Psi_{m,{\beta}}^{\bar{\alpha}}*U^{0}_{\infty}$
and
$K* U^{0}_{1}=\Psi_{m,{\beta}}^{\bar{\alpha}}*U^{0}_{1}$, which are
generated by kernels of the form \eqref{eq:4},
consist of $2\pi$-periodic functions that are analytic
in the strip
$
|\operatorname{Im}z|
<
\ln\frac{1}{\max\{q_i\}_{i=1}^{m}}
$.

We consider the problem of finding the exact
values of the best approximations in the mean of the kernels
$K(t)=\Psi_{m,{\beta}}^{\bar{\alpha}}(t)$
of the form \eqref{eq:4}, that is, of the quantities
\begin{equation}
E_n(K)_L
=
\inf_{t_{n-1}\in\mathcal{T}_{n-1}}
\left\|
\sum_{i=1}^{m}\alpha_{i}\Psi_{\beta}^{(i)}
-t_{n-1}(\cdot)
\right\|_1,
\label{eq:8}
\end{equation}
as well as the problem of the exact values of the quantities
\begin{equation}
E_n(K*U_{\infty}^{0})_C
=
\sup_{f\in K*U_{\infty}^{0}}
E_n(f)_C,
\label{eq:9}
\end{equation}
and
\begin{equation}
E_n(K*U_{1}^{0})_L
=
\sup_{f\in K*U_{1}^{0}}
E_n(f)_L,
\label{eq:10}
\end{equation}
where $E_n(f)_C$ and $E_n(f)_L$ are defined by formulas \eqref{eq:1} and \eqref{eq:2}, respectively.

In the case where the role of $K(t)$ of the form \eqref{eq:4} is played by nontrivial linear combinations of different Poisson kernels $P_{q_i, \beta}^{(i)}(t)$ with the same phase shift $\frac{\beta\pi}{2}$
\begin{equation*}
K(t)=
P_{m,{\beta}}^{\bar{\alpha},\bar{q}}(t)
=
\sum_{i=1}^{m}
\alpha_i\ P_{q_i,\beta}^{(i)}(t),
\quad
\alpha_i\in\mathbb{R},
\quad
\sum_{i=1}^{m}\alpha_i^2>0,
\quad
q_i\in(0,1),
\quad
q_i\ne q_j,
\quad i\ne j,
\end{equation*}
where
\begin{equation}\label{eq:11}
P_{q_i,\beta}^{(i)}(t)
=
\sum_{k=1}^{\infty}
q^{k}_{i}\cos (kt- \frac{\beta\pi}{2}), \ \ q_{i} \in (0,1), \ \  i=\overline{1,m}, \ \beta\in\mathbb{R},
\end{equation}
or by linear combinations of different
Bernoulli kernels $D_{r_i}(t)$
with odd exponents, that is, when
\[
K(t)
=
\sum_{i=1}^{m}\alpha_i D_{r_i}(t),
\qquad
\alpha_i\in\mathbb{R},
\qquad
\sum_{i=1}^{m}\alpha_i^2>0,
\qquad
r_i=2\ell_i {-1}, \ \ell_i\in\mathbb{N},
\]
where
\begin{equation}
D_{r_i}(t)
=
\sum_{k=1}^{\infty}
\frac{1}{k^{r_i}}
\cos\left(kt-\frac{r_i\pi}{2}\right)
=
\sum_{k=1}^{\infty}
(-1)^{\frac{r_i-1}{2}}
\frac{\sin kt}{k^{r_i}},
\qquad
i=\overline{1,m}, 
\label{eq:12}
\end{equation}
 the problem of finding the exact values of the quantities
\eqref{eq:8}, \eqref{eq:9} and \eqref{eq:10}
was solved in the paper~\cite{ref_2},
which contains a detailed historical survey
and
 the corresponding
bibliography. In a certain sense, the present paper can be regarded as a continuation of the research of the paper~\cite{ref_2}. The most thoroughly studied, in the context of finding the exact values of the quantities \eqref{eq:8}--\eqref{eq:10}, is the classical case $m=1$
(see, for example, the papers \cite{ref_3}--\cite{ref_17}).
Therefore, the main emphasis in this paper is placed
on the case $m = 2,3,\ldots$.

The main difficulty in solving the problem
of the exact values of the quantities
\eqref{eq:8}--\eqref{eq:10} consists
in verifying, for the generating kernel $K$ that generates the classes
 $K*U_{\infty}^{0}$
and $K*U_{1}^{0}$,  the Nikol'skii condition $A_{n}^{*}$,
or the more stringent, but more transparent than $A_{n}^{*}$, Nagy condition $N_{n}^{*}$
(see \cite{ref_8, ref_9, ref_15, ref_18, ref_19, ref_20}).

\medskip

\textbf{Definition 1.}
{\it It is said that a summable $2\pi$-periodic function
$K(t)$ that is not identically equal to zero
satisfies the condition $A_n^*$,
$n\in\mathbb{N}$ ($K\in A_n^*$),
if there exist a trigonometric polynomial
$T_{n-1}^*(t)$ of degree $n-1$ and a positive
number $\lambda\leq\frac{\pi}{n}$ such
that if
$\Delta(t)=K(t)-T_{n-1}^*(t)$,
$\varphi^*(t)=\operatorname{sign}\Delta(t)$,
then for almost all $t$ the equality
$\varphi^*(t+\lambda)=-\varphi^*(t)$ holds.}

In \cite{ref_9} it was shown that as $\lambda$
one can always take the number
$\lambda^*=\frac{\pi}{n^*}$,
where $n^*$ is a natural number
not less than $n$.

\medskip

\textbf{Definition 2.}
{\it
It is said that a summable $2\pi$-periodic function
$K(t)$ that is not identically equal to zero
satisfies the condition $N_n^*$,
$n\in\mathbb{N}$ ($K\in N_n^*$),
if there exist a trigonometric polynomial
$T_{n-1}^*(t)$ of degree $n-1$ and a point
$\xi\in\left[0,\frac{\pi}{n}\right)$
such that the difference
$K(t)-T_{n-1}^*(t)$ changes sign
on $[0,2\pi)$ at the points
$t_k=\xi+\frac{k\pi}{n}$,
$k=0,1,\ldots,2n-1$, and only at them.}

Definitions 1 and 2 directly
imply the inclusion
$N_n^*\subset A_n^*$, $n\in\mathbb{N}$.

In the paper by S.~M.~Nikol'skii~\cite{ref_9} it was proved
that if the kernel $K$ satisfies the condition $A_n^*$,
then for the convolution classes $K*U_\infty^0$ and $K*U_1^0$
generated by this kernel
\begin{equation}
E_n(K*U_\infty^0)_C
=
\frac{1}{\pi}E_n(K)_L
=
\frac{1}{\pi}
\int_0^{2\pi}
\left|K(t)-T_{n-1}^*(t)\right|\,dt,
\label{eq:13}
\end{equation}
\begin{equation}
E_n(K*U_1^0)_L
=
\frac{1}{\pi}E_n(K)_L
=
\frac{1}{\pi}
\int_0^{2\pi}
\left|K(t)-T_{n-1}^*(t)\right|\,dt,
\label{eq:14}
\end{equation}
where $T_{n-1}^*(t)$ is the
trigonometric polynomial that appears
in Definition 1.

In the case where the kernel $K(t)$ satisfies
the condition $N_n^*$, in addition to \eqref{eq:13},
\eqref{eq:14}, the following equality also holds
\begin{equation}
\begin{aligned}
\frac{1}{\pi}
\int_0^{2\pi}
\left|K(t)-T_{n-1}^*(t)\right|\,dt
&=
\left|
\frac{1}{\pi}
\int_0^{2\pi}
K(t)\operatorname{sign}
\sin n(t-\xi)\,dt
\right|,
\end{aligned}
\label{eq:15}
\end{equation}
where $T_{n-1}^*(t)$ and $\xi$ are, respectively, the same trigonometric
polynomial and the same point that appear
in Definition 2.

We also note that, owing to the papers
\cite{ref_8, ref_9}, in the case where the generating kernels
$K$ satisfy the condition $N_n^*$ or
$A_n^*$, one can specify a linear
polynomial method of approximation
$L_{n-1}^*(f)$ of functions $f$ from the classes $K*U_{\infty}^0$ and $K*U_1^0$ for which the following equalities hold
\[
\mathcal{E}
(K*U_\infty^0;L_{n-1}^*)_C
=
\sup_{f\in K*U_\infty^0}
\|f(\cdot)-L_{n-1}^*(f;\cdot)\|_C
=
E_n(K*U_\infty^0)_C,
\]
\[
\mathcal{E}
(K*U_1^0; L_{n-1}^*)_L
=
\sup_{f\in K*U_1^0}
\|f(\cdot)-L_{n-1}^*(f;\cdot)\|_L
=
E_n(K*U_1^0)_L.
\]

\noindent The last equalities mean that
the linear polynomial method
$L_{n-1}^*$ is the best one on the convolution
classes $K*U_\infty^0$ and $K*U_1^0$
among all polynomial linear
approximation methods in the metrics
of the spaces $C$ and $L$, respectively.

Examples of kernels that satisfy the condition
$N_n^*$ (and, hence, $A_n^*$) for all $n\in\mathbb N$ are, in particular, 
\begin{itemize}
\item the
Weyl--Nagy kernels $D_{r,\beta}(t)$ \cite{ref_12, ref_15}:
\begin{equation}
D_{r,\beta}(t)
=
\sum_{k=1}^{\infty}
\frac{\cos\left(kt-\frac{\beta\pi}{2}\right)}{k^ r},
\qquad
r>0,\quad \beta\in\mathbb R;
\label{eq:16}
\end{equation}

\item the Poisson kernels
$P_{q,\beta}(t)$ \cite{ref_7, ref_10, ref_11, ref_15}

\begin{equation}
P_{q,\beta}(t)
=
\sum_{k=1}^{\infty}
q^k\cos\left(kt-\frac{\beta\pi}{2}\right),
\quad q\in(0,1),\quad \beta\in\mathbb{R};
\label{eq:17}
\end{equation}

\item the kernels 
$N_{r,q,\beta}(t)$ \cite{ref_14}:

\begin{equation}
N_{r,q,\beta}(t)
=
\sum_{k=1}^{\infty}
\frac{q^k}{k^r}
\cos\left(kt-\frac{\beta\pi}{2}\right),
\quad q\in(0,1),\quad
r\in\mathbb{N},\quad \beta\in\mathbb{R};
\label{eq:18}
\end{equation}

\item cyclic variation diminishing (CVD) kernels, that is, functions $K\in L_1$ such
that for any $\varphi\in C$ the number of sign
changes on $[0,2\pi)$ of the convolution $K*\varphi$
does not exceed the number of sign changes on $[0,2\pi)$
of the function $\varphi$ \cite{ref_19};

\item the even kernels $\Psi_0(t)$ of the form

\begin{equation}
\Psi_0(t)=
\sum_{k=1}^{\infty}\psi(k)\cos kt,
\quad
\lim_{k\to\infty}\psi(k)=0,
\quad
\psi(k)>0
\label{eq:19}
\end{equation}
 with thrice monotone Fourier coefficients:

\[
\Delta\psi(k):=\psi(k)-\psi(k+1)\geq 0,
 \ \ 
\Delta^2\psi(k):=
\Delta(\Delta\psi(k))\geq 0,
\ \ 
\Delta^3\psi(k):=
\Delta(\Delta^2\psi(k))\geq 0
\]
\cite{ref_8, ref_9, ref_15};

\item the odd kernels $\Psi_1(t)$ of the form

\begin{equation}
\Psi_1(t)=
\sum_{k=1}^{\infty}\psi(k)\sin kt,
\quad
\psi(k)>0,
\quad
\sum_{k=1}^{\infty}\frac{\psi(k)}{k}<\infty
\label{eq:20}
\end{equation}

 with a convex sequence
of Fourier coefficients:

\[
\Delta\psi(k)=
\psi(k)-\psi(k+1)\geq 0,
 \ \ 
\Delta^2\psi(k)=
\Delta(\Delta\psi(k))\geq 0
\]
\noindent \cite{ref_8, ref_9, ref_15}.

\end{itemize}

As proved in \cite{ref_16}, the condition $N_n^*$
for all numbers  $n$, starting from a certain index $n_0$, is satisfied by arbitrary kernels $\Psi_\beta(t)$

\begin{equation}
\Psi_\beta(t)=
\sum_{k=1}^{\infty}
\psi(k)\cos\left(kt-\frac{\beta\pi}{2}\right),
\quad
\psi(k)>0,\quad \beta\in\mathbb{R},
\label{eq:21}
\end{equation}
for which $\psi\in \mathcal{D}_q$, $q\in[0,1)$, that is,
\begin{equation}
\lim_{k\to\infty}
\frac{\psi(k+1)}{\psi(k)}=q.
\label{eq:22}
\end{equation}

At the same time, one can give examples of kernels $K$, polynomials
$T_{n-1}^{*}\in\mathcal{T}_{2n-1}$ and numbers
$\xi$, $0\leq\xi<\frac{\pi}{n}$, for which the difference
$
K(t)-T_{n-1}^{*}(t)
$
alternately changes sign at more than  $2n$
uniformly spaced points on
$[0,2\pi)$.

In particular, in the paper \cite{ref_2}
for any $n\in\mathbb{N}$ the existence was proved of linear combinations of
$m$ ($m\in\mathbb{N}\setminus\{1\}$)
Bernoulli kernels
$
D_{r_j}(t)=
\sum_{k=1}^{\infty}
(-1)^{\frac{r_j-1}{2}}
\frac{\sin kt}{k^{r_j}},$
$r_j=2l_j-1,$
$l_j\in\mathbb{N},$
$j=\overline{1,m},
$ $m\in\mathbb{N}\setminus\{1\}$
where $r_i \neq r_j$ for $i\neq j$, and of linear combinations of $m$
conjugate Poisson kernels
$
P_{q_j,1}(t)=
\sum_{k=1}^{\infty}q_j^k\sin kt,
\qquad
q_j\in(0,1),
$
$j=\overline{1,m},
$ $m\in\mathbb{N}\setminus\{1\}$, where $q_{i}\neq q_j$ for $i\neq j$,
such that they satisfy the
 Nikol'skii condition
$A_n^{*}$, and at the same time do not
satisfy the Nagy condition $N_n^{*}$.
For the kernels $K$ defined by the indicated linear combinations, there exist polynomials $T_{n-1}^*$ such that the difference $K(t)-T_{n-1}^*(t)$ alternately changes sign on $[0, 2\pi)$ at $2n+2m-2$ uniformly distributed points of the form $t_k=\frac{k\pi}{n+m-1}$, $k=\overline{0,2n+2m-3}$, and only at them.

\section{Main result}

We assume that the kernel $K$ generating
the convolution classes $K*U_\infty^0$ and $K*U_1^0$
is represented as a nontrivial
linear combination of kernels
$\Psi_\beta^{(i)}(t)$ of the form

\begin{equation}
\Psi_\beta^{(i)}(t):=
\sum_{k=1}^{\infty}
\psi_i(k)
\cos\left(kt-\frac{\beta\pi}{2}\right),
\quad
\beta\in\mathbb{R},\quad
\psi_i(k)>0,\quad
\sum_{k=1}^{\infty}\psi_i(k)<\infty, i=\overline{1,m}
\label{eq:23}
\end{equation}

that is,

\begin{align}\label{eq:24}
K(t)
=\Psi_{m,\beta}^{\vec{\alpha}}(t)
=\sum_{i=1}^{m}
\alpha_i\Psi_\beta^{(i)}(t)
= 
\sum_{i=1}^{m}\alpha_i
\sum_{k=1}^{\infty}
\psi_i(k)
\cos\left(kt-\frac{\beta\pi}{2}\right), \ 
m\in\mathbb{N},\quad
\alpha_i\in\mathbb{R}\setminus\{0\}.
\end{align}

In addition, we will require
that the sequences
$\{\psi_i(k)\}_{k=1}^{\infty}$
of the moduli of the Fourier coefficients of each
of the kernels $\Psi_\beta^{(i)}$ of the form (23)
satisfy the limit D'Alembert
condition

\begin{equation}
\lim_{k\to\infty}
\frac{\psi_i(k+1)}{\psi_i(k)}
=q_i,
\quad q_i\in(0,1),
\label{eq:25}
\end{equation}

with distinct exponents $q_i$,
which are arranged in decreasing order

\begin{equation}
0<q_m<q_{m-1}<\ldots<q_2<q_1<1.
\label{eq:26}
\end{equation}

The main result of this paper is
the following statement.

\textbf{Theorem 1.}
{\it 
For any kernel
$K(t)=\Psi_{m,\beta}^{\bar{\alpha}}(t)$
of the form (24) subject to conditions
(25) and (26), there exists a number $n_0$
such that for all $n\geq n_0$
the Nagy condition $N_n^*$ holds
($\Psi_{m,\beta}^{\bar{\alpha}}\in N_n^*$)
and, as a consequence, for the convolution classes generated
by this kernel the following equalities hold

\begin{align}
E_n\left(
\Psi_{m,\beta}^{\bar{\alpha}}
*U_\infty^0
\right)_C
&
=
E_n\left(
\Psi_{m,\beta}^{\bar{\alpha}}
*U_1^0
\right)_L
=
\frac{1}{\pi}
E_n\left(
\Psi_{m,\beta}^{\bar{\alpha}}
\right)_L
=
\left\|
\Psi_{m,\beta}^{\bar{\alpha}}
*
\operatorname{sign}\sin n(\cdot)
\right\|_C
\notag \\
&=
\frac{4}{\pi}
\left|
\sum_{i=1}^{m}\alpha_i
\sum_{k=0}^{\infty}
\frac{\psi_i((2k+1)n)}{2k+1}
\sin\left(
(2k+1)\theta_n\pi
-\frac{\beta\pi}{2}
\right)
\right|,
\label{eq:27}
\end{align}

where $\theta_n$ is the unique root on $[0,1)$
of the equation}

\begin{equation}
\sum_{i=1}^{m}\alpha_i
\sum_{k=0}^{\infty}
\psi_i((2k+1)n)
\cos\left(
(2k+1)\theta_n\pi
-\frac{\beta\pi}{2}
\right)=0.
\label{eq:28}
\end{equation}

\medskip

\textbf{Proof of Theorem 1.}
Since for $m=1$ Theorem 1 was established in \cite{ref_16} (see also \cite{ref_15}), we assume that $m\geq 2$.
We represent the kernel
$K(t)=\Psi_{m,\beta}^{\bar{\alpha}}(t)$
of the form (24) as follows:

\begin{equation}
\Psi_{m,\beta}^{\bar{\alpha}}(t)
=
\sum_{k=1}^{\infty}
\psi(k)
\cos\left(
kt-\frac{\beta\pi}{2}
\right),
\label{eq:29}
\end{equation}

where

\begin{equation}
\psi(k):=
\sum_{i=1}^{m}\alpha_i\psi_i(k).
\label{eq:30}
\end{equation}

Let us prove that if for all
$i=\overline{1,m}$ conditions
(25) and (26) hold, that is,

\begin{equation}
\psi_i\in \mathcal{D}_{q_i},
\quad i=\overline{1,m},
\quad
0<q_m<q_{m-1}<\ldots<q_2<q_1<1,
\label{eq:31}
\end{equation}
\noindent then the sequence $\psi(k)$ of the form (30)
satisfies the D'Alembert condition $\mathcal{D}_{q_1}$
($\psi\in \mathcal{D}_{q_1}$):

\begin{equation}
\lim_{k\to\infty}
\frac{\psi(k+1)}{\psi(k)}
=q_1.
\label{eq:32}
\end{equation}
\noindent To this end, taking into account formulas (29)--(31),
we represent the ratio $\psi(k+1)/\psi(k)$ in the form

\begin{align}\label{eq:33}
\frac{\psi(k+1)}{\psi(k)}
&=
\frac{\displaystyle\sum_{i=1}^{m}\alpha_i\psi_i(k+1)}
{\displaystyle\sum_{i=1}^{m}\alpha_i\psi_i(k)}
=
\frac{\displaystyle\alpha_1\psi_1(k+1)+
\sum_{i=2}^{m}\alpha_i\psi_i(k+1)}
{\displaystyle\alpha_1\psi_1(k)+
\sum_{i=2}^{m}\alpha_i\psi_i(k)}
\notag \\
&=
\frac{
\displaystyle
\frac{\psi_1(k+1)}{\psi_1(k)}
+
\sum_{i=2}^{m}
\frac{\alpha_i\psi_i(k+1)}{\alpha_1\psi_1(k)}
}{
\displaystyle
1+
\sum_{i=2}^{m}
\frac{\alpha_i\psi_i(k)}{\alpha_1\psi_1(k)}
}
\notag \\
&=
\frac{
\displaystyle
q_1+\frac{\psi_1(k+1)}{\psi_1(k)}-q_1+
\sum_{i=2}^{m}
\frac{\alpha_i\psi_i(k+1)}{\alpha_1\psi_1(k)}
}{
\displaystyle
1+
\sum_{i=2}^{m}
\frac{\alpha_i\psi_i(k)}{\alpha_1\psi_1(k)}
}
=q_1+\delta_k,
\end{align}

where

\begin{equation}
\delta_k:=
\frac{
\displaystyle
\frac{\psi_1(k+1)}{\psi_1(k)}-q_1+
\sum_{i=2}^{m}
\frac{\alpha_i\psi_i(k+1)}{\alpha_1\psi_1(k)}
-q_1\sum_{i=2}^{m}
\frac{\alpha_i\psi_i(k)}{\alpha_1\psi_1(k)}
}{
\displaystyle
1+\sum_{i=2}^{m}
\frac{\alpha_i\psi_i(k)}{\alpha_1\psi_1(k)}
}.
\label{eq:34}
\end{equation}

It follows from \eqref{eq:33} that equality \eqref{eq:32} holds if
and only if

\begin{equation}
\lim_{k\to\infty}\delta_k=0.
\label{eq:35}
\end{equation}

Let us find an upper estimate for the quantity $|\delta_{k}|$.
We set

\begin{equation}
\delta_{i,k}:=
\frac{\psi_i(k+1)}{\psi_i(k)}-q_i,
\qquad
\varepsilon_{i,k}:=\sup_{l\geq k}|\delta_{i,l}|,
\qquad
i=\overline{1,m},\quad k\in\mathbb{N}.
\label{eq:36}
\end{equation}

By virtue of \eqref{eq:25} and \eqref{eq:36}, $\delta_{i,k}\to 0$ as
$k\to\infty$, and therefore for each
$i=\overline{1,m}$ there exists a number
$k^*(i)$ such that

\[
|\delta_{i,k}|\leq\frac{q_1-q_2}{4},
\qquad k\geq k^*(i).
\]

and, hence, for all
$k\geq k^*:=\max\limits_{1\leq i\leq m}
\{k^*(i)\}$

\begin{equation}
\max_{1\leq i\leq m}\{|\delta_{i,k}|\}
\leq\frac{q_1-q_2}{4},
\qquad k\geq k^*.
\label{eq:37}
\end{equation}

Taking into account \eqref{eq:36}, for all $k\geq k^*$

\begin{equation}
\psi_i(k)
=\psi_i(k^*)
\frac{\psi_i(k^*+1)}{\psi_i(k^*)}
\cdots
\frac{\psi_i(k)}{\psi_i(k-1)}
=\psi_i(k^*)
\prod_{\nu=k^*}^{k-1}
(q_i+\delta_{i,\nu}),
\qquad i=\overline{1,m}.
\label{eq:38}
\end{equation}

 Hence, for all $i=2,3,\ldots,m$,
by virtue of \eqref{eq:36}, \eqref{eq:37} and \eqref{eq:38} 

\begin{align}
\frac{\psi_i(k)}{\psi_1(k)}
&=
\frac{\psi_i(k^*)}{\psi_1(k^*)}
\frac{
\displaystyle\prod_{\nu=k^*}^{k-1}
(q_i+\delta_{i,\nu})
}{
\displaystyle\prod_{\nu=k^*}^{k-1}
(q_1+\delta_{1,\nu})
}
=
\frac{\psi_i(k^*)}{\psi_1(k^*)}
\prod_{\nu=k^*}^{k-1}
\frac{q_i+\delta_{i,\nu}}
{q_1+\delta_{1,\nu}}
\leq
\frac{\psi_i(k^*)}{\psi_1(k^*)}
\prod_{\nu=k^*}^{k-1}
\frac{q_i+\frac{q_1-q_2}{4}}
{q_1-\frac{q_1-q_2}{4}}
\notag \\
\leq &
\frac{\psi_i(k^*)}{\psi_1(k^*)}
\prod_{\nu=k^*}^{k-1}
\frac{
q_2+\frac{q_1-q_2}{4}
}{
q_1-\frac{q_1-q_2}{4}
}
=
\frac{\psi_i(k^*)}{\psi_1(k^*)}
\left(
\frac{3q_2+q_1}{3q_1+q_2}
\right)^{k-k^*}
.
\label{eq:39}
\end{align}

Since

\begin{equation}
0<
\frac{3q_2+q_1}{3q_1+q_2}<1,
\label{eq:40}
\end{equation}
\noindent the right-hand side in \eqref{eq:39} decreases to zero as $k\rightarrow\infty$ at the rate of a geometric progression with ratio
$
\frac{3q_2+q_1}{3q_1+q_2}.
$

Taking into account \eqref{eq:39}, we can write
that for $k>k^*$ the following estimate holds

\begin{align}
&\left|
\sum_{i=2}^{m}
\frac{\alpha_i\psi_i(k)}
{\alpha_1\psi_1(k)}
\right|
\leq
\sum_{i=2}^{m}
\frac{|\alpha_i|}{|\alpha_1|}
\frac{\psi_i(k)}{\psi_1(k)}
\leq
\sum_{i=2}^{m}
\frac{|\alpha_i|}{|\alpha_1|}
\frac{\psi_i(k^*)}{\psi_1(k^*)}
\left(
\frac{3q_2+q_1}{3q_1+q_2}
\right)^{k-k^*}
\notag\\
&
\leq
\max_{1\leq i\leq m}
\left\{
\frac{|\alpha_i|\psi_i(k^*)}
{|\alpha_1|\psi_1(k^*)}
\right\}
\left(
\frac{3q_1+q_2}{3q_2+q_1}
\right)^{k^*}
\sum_{i=2}^{m}
\left(
\frac{3q_2+q_1}{3q_1+q_2}
\right)^{k}
=
M_m
\left(
\frac{3q_2+q_1}{3q_1+q_2}
\right)^{k}.
\label{eq:41}
\end{align}

where
\[
M_m:=(m-1)
\frac{
\max\limits_{2\leq i\leq m}
\{|\alpha_i|\psi_i(k^*)\}
}{
|\alpha_1|\psi_1(k^*)
}
\left(
\frac{3q_1+q_2}{3q_2+q_1}
\right)^{k^*}.
\]

Similarly, taking into account
\eqref{eq:36}, \eqref{eq:37}
and \eqref{eq:41}, for $k>k^*$
we obtain

\begin{align}
&\left|
\sum_{i=2}^{m}
\frac{\alpha_i\psi_i(k+1)}
{\alpha_1\psi_1(k)}
-
q_1
\sum_{i=2}^{m}
\frac{\alpha_i\psi_i(k)}
{\alpha_1\psi_1(k)}
\right|
=
\left|
\sum_{i=2}^{m}
\frac{
\alpha_i\psi_i(k+1)
-q_1\alpha_i\psi_i(k)
}{
\alpha_1\psi_1(k)
}
\right|
\notag\\
&=
\left|
\sum_{i=2}^{m}
\frac{
\alpha_i\psi_i(k)
\left(
\frac{\psi_i(k+1)}{\psi_i(k)}
-q_1
\right)
}{
\alpha_1\psi_1(k)
}
\right|
=
\left|
\sum_{i=2}^{m}
\frac{
\alpha_i\psi_i(k)
}{
\alpha_1\psi_1(k)
}
\left(
\frac{\psi_i(k+1)}{\psi_i(k)}
-q_1
\right)
\right|
\notag\\
&=
\left|
\sum_{i=2}^{m}
\frac{
\alpha_i\psi_i(k)
}{
\alpha_1\psi_1(k)
}
(q_i+\delta_{i,k}-q_1)
\right|
\leq
\sum_{i=2}^{m}
\frac{
|\alpha_i|\psi_i(k)
}{
|\alpha_1|\psi_1(k)
}
|q_i-q_1+\delta_{i,k}|
\notag
\\
&
<
\left(
q_1+\frac{q_1-q_2}{4}
\right)
\sum_{i=2}^{m}
\frac{
|\alpha_i|\psi_i(k)
}{
|\alpha_1|\psi_1(k)
}
<
\frac{5}{4}q_1 M_m
\left(
\frac{3q_2+q_1}{3q_1+q_2}
\right)^k.
\label{eq:42}
\end{align}

Denote by $n^*$ the smallest
of the numbers $k>k^*$
that ensures the inequality

\begin{equation*}
M_m
\left(
\frac{3q_2+q_1}{3q_1+q_2}
\right)^k<1.
\end{equation*}

The existence of such a number 
$n^*$ follows from \eqref{eq:40}.

From formulas \eqref{eq:34}, \eqref{eq:36},
\eqref{eq:41} and \eqref{eq:42},
for the quantity

\begin{equation}
\varepsilon_k:=
\sup_{\nu\geq k}|\delta_{\nu}|
\label{eq:43}
\end{equation}

we obtain the following estimate:

\begin{equation}
\varepsilon_k
\leq
\frac{
\varepsilon_{1,k}
+
\frac{5}{4}q_1M_m
\left(
\frac{3q_2+q_1}{3q_1+q_2}
\right)^k
}{
1-
M_m
\left(
\frac{3q_2+q_1}{3q_1+q_2}
\right)^k
},
\qquad k\geq n^*, \ k\in\mathbb{N}.
\label{eq:44}
\end{equation}

By virtue of \eqref{eq:31} and \eqref{eq:40}, as $k\rightarrow \infty$
the right-hand side of inequality \eqref{eq:44}
tends to zero, and hence
$\varepsilon_k\to0$  and \eqref{eq:35} holds.
Thus, equality \eqref{eq:32}
is proved.

According to Theorem 5 of the paper \cite{ref_17}
(see also \cite{ref_15, ref_16}), if for the kernel $K(t)$ of the form
\[
K(t)=\sum_{k=1}^{\infty}
\psi(k)\cos\left(kt-\frac{\beta\pi}{2}\right),
\quad \psi(k)>0,\quad \beta\in\mathbb{R},
\]
the sequence $\psi=\psi(k)$ satisfies
the condition $\mathcal{D}_q$, $q\in(0,1)$, then there exists
a number $n_0$ depending on $\psi$ such
that for all $n\geq n_0$, $n\in\mathbb{N}$, $\beta\in\mathbb{R}$, 
the inclusion $K\in N_n^*$ holds,
and the equalities
\eqref{eq:13}, \eqref{eq:14} and \eqref{eq:15} hold.
In this case, in formula \eqref{eq:15}
$\xi=\theta_n\pi/n$, where $\theta_n$ is
the unique root on $[0,1)$ of the equation
\begin{equation}
\sum_{k=0}^{\infty}
\psi((2k+1)n)
\cos\left((2k+1)\theta_n\pi
-\frac{\beta\pi}{2}\right)=0,
\label{eq:45}
\end{equation}
and the polynomial $T_{n-1}^*$ is uniquely
determined by the set
of interpolation conditions
\[
T_{n-1}^*
\left(\frac{\theta_n\pi+k\pi}{n}\right)
=
K\left(\frac{\theta_n\pi+k\pi}{n}\right),
\quad k=0,1,\ldots,2n-2.
\]

Considering $\psi(k)$ of the form  \eqref{eq:30},
from \eqref{eq:45} we obtain equality  \eqref{eq:28},
and from formulas \eqref{eq:13}, \eqref{eq:14} \eqref{eq:15}  --- equalities  \eqref{eq:27}.

Theorem 1 is proved.

\textbf{Remark 1.}
{\it 
Based on the proof of Theorem 3 of the paper \cite{ref_16},
as well as estimate  \eqref{eq:44}, it is easy to verify that
the number $n_0$ that appears
in the statement of Theorem 1
can be specified explicitly
as the smallest natural number $n$,
$n\geq n^*$, starting from which
the following inequality holds
\begin{equation}
\frac{5+3q_1^2}{1-q_1^2}
\frac{(1+q_1^2)^{2n}}
{2^{2n} \cdot\sqrt{1-\dfrac{(1+q_1^2)^{2n}}{2^{2n-1}}}}
+\varepsilon_n(2+\varepsilon_n)
\leq (1-q_1)^2,
\label{eq:46}
\end{equation}
where the quantity $\varepsilon_n$ is defined in  \eqref{eq:43}.
The existence of such a number $n_0$
follows from the fact of the monotone decrease
to zero of the left-hand side of inequality
\eqref{eq:46} in $n$ as $n\to\infty$.
}

For $\beta\in\mathbb{Z}$, equalities  \eqref{eq:27}
can be simplified.

If $\beta=2\nu$, $\nu\in\mathbb{Z}$,
then, as is easy to verify, for
an arbitrary nontrivial set
$\{\alpha_i\}_{i=1}^{m}$ and an arbitrary
set of sequences
$\{\psi_i(k)\}_{k=1}^{\infty}$,
satisfying conditions  \eqref{eq:25} and  \eqref{eq:26},
the unique root on $[0,1)$ of the equation
 \eqref{eq:28} is the value $\theta_n=\frac12$
and in this case
\begin{equation}
\begin{aligned}
&\sum_{i=1}^{m}\alpha_i
\sum_{k=0}^{\infty}
\frac{\psi_i((2k+1)n)}{2k+1}
\sin\left((2k+1)\theta_n\pi
-\frac{\beta\pi}{2}\right)
\\
&\qquad =
(-1)^\nu
\sum_{i=1}^{m}\alpha_i
\sum_{k=0}^{\infty}
(-1)^k
\frac{\psi_i((2k+1)n)}{2k+1}.
\end{aligned}
\label{eq:47}
\end{equation}

Similarly, if $\beta=2\nu-1$,
$\nu\in\mathbb{Z}$, then the unique root on
$[0,1)$ of equation  \eqref{eq:28}
is the value $\theta_n=0$, and then
\begin{equation}
\begin{aligned}
&\sum_{i=1}^{m}\alpha_i
\sum_{k=0}^{\infty}
\frac{\psi_i((2k+1)n)}{2k+1}
\sin\left((2k+1)\theta_n\pi
-\frac{\beta\pi}{2}\right)
\\
&\qquad =
(-1)^\nu
\sum_{i=1}^{m}\alpha_i
\sum_{k=0}^{\infty}
\frac{\psi_i((2k+1)n)}{2k+1}.
\end{aligned}
\label{eq:48}
\end{equation}

Hence, on the basis of \eqref{eq:47} and
\eqref{eq:48}, for $\beta\in\mathbb{Z}$
from Theorem 1 we obtain the following statement.

\medskip

\textbf{Theorem 2.}
{\it 
If $\beta\in\mathbb{Z}$, then under
conditions  \eqref{eq:25} and  \eqref{eq:26}
the kernels $\Psi_{m,\beta}^{\bar{\alpha}}(t)$
of the form  \eqref{eq:24} satisfy the
Nagy condition $N_n^*$ for all
$n\in\mathbb{N}$, starting from a certain
index $n_0$, and for such $n$
the following equalities hold}
\begin{equation}
\begin{aligned}
&E_n\left(
\Psi_{m,\beta}^{\bar{\alpha}}
*U_\infty^0
\right)_C
=
E_n\left(
\Psi_{m,\beta}^{\bar{\alpha}}
*U_1^0
\right)_L
=
\frac{1}{\pi}
E_n\left(
\Psi_{m,\beta}^{\bar{\alpha}}
\right)_L
=
\left\|
\Psi_{m,\beta}^{\bar{\alpha}}
*
\operatorname{sign}\sin n(\cdot)
\right\|_C
\\
&=
\begin{cases}
\displaystyle
\frac{4}{\pi}
\left|
\sum_{i=1}^{m}\alpha_i
\sum_{k=0}^{\infty}
(-1)^k
\frac{\psi_i((2k+1)n)}{2k+1}
\right|,
&
\beta=2\nu,\quad \nu\in\mathbb{Z},
\\[3ex]
\displaystyle
\frac{4}{\pi}
\left|
\sum_{i=1}^{m}\alpha_i
\sum_{k=0}^{\infty}
\frac{\psi_i((2k+1)n)}{2k+1}
\right|,
&
\beta=2\nu+1,\quad \nu\in\mathbb{Z}.
\end{cases}
\end{aligned}
\label{eq:49}
\end{equation}

\section{Corollaries}

Important examples of kernels
$\Psi_{\beta}^{(i)}$
of the form \eqref{eq:23} that satisfy
conditions  \eqref{eq:25} of Theorems 1 and 2 are:

\begin{itemize}

\item the polyharmonic Poisson kernels
\begin{equation}
P_{q_i, \beta}^{(i)}(\ell, t)
=
\sum_{k=1}^{\infty}
\psi_{\ell, i}(k)
\cos\left(kt-\frac{\beta\pi}{2}\right), \ i=\overline{1,m}, \ell \in \mathbb{N}, \beta\in \mathbb{R},
\label{eq:50}
\end{equation}
where
\begin{equation}
\psi_{\ell, i}(k)
=
q_i^k
\left(
1+\sum_{j=1}^{\ell-1}
\frac{(1-q_i^2)^j}  {j! 2^j}
\prod_{\nu=0}^{j-1}(k+2\nu)\right),
\qquad q_i\in(0,1);
\label{eq:51_extr}
\end{equation}

\item the kernels of analytic functions
\begin{equation}
\mathcal{P}_{q_i,\beta}^{(i)}(t)
=
\sum_{k=1}^{\infty}
\frac{2}{q_i^k+q_i^{-k}}
\cos\left(kt-\frac{\beta\pi}{2}\right), \ i=\overline{1,m}, \ \beta\in \mathbb{R}, \ q_i\in(0,1),
\label{eq:51}
\end{equation}

\item the Neumann kernels
\begin{equation}
N_{q_i,\beta}^{(i)}(t)
=
\sum_{k=1}^{\infty}
\frac{q_i^k}{k}
\cos\left(kt-\frac{\beta\pi}{2}\right),
\qquad q_i\in(0,1), \ \beta\in \mathbb{R},
\label{eq:52}
\end{equation}
and others.

\end{itemize}

As shown in \cite{ref_21, ref_22}, for the quantities
\begin{equation}
\varepsilon_{i,n}^{(\ell)}
=
\sup_{k\geq n}
\left|
\frac{\psi_{\ell,}i(k+1)}{\psi_{\ell,i}(k)}
-q_i
\right|,
\label{eq:53}
\end{equation}
where $\psi_{\ell,i}(k)$ is of the form \eqref{eq:51_extr}, the following
estimates hold
\begin{equation}
\varepsilon_{i,n}^{(\ell)}
\leq
\frac{2l-3}{n}q_i,
\qquad
l=2,3,\ldots,
\qquad
i=\overline{1,m}, \ n\in\mathbb{N},
\label{eq:54}
\end{equation}
\begin{equation}
\varepsilon_{i,n}^{(1)}=0,
\qquad i=\overline{1,m}, \ n\in\mathbb{N}.
\label{eq:55}
\end{equation}

As follows from \cite{ref_23}, for the sequences $\psi_i(k)=\frac{2}{q_i^k+q_i^{-k}}$ of the moduli of the Fourier coefficients of the kernels $\mathcal{P}_{q_{i}, \beta}^{(i)}$ of the form \eqref{eq:51}, for the quantities $\varepsilon_{i,n}$ defined in 
\eqref{eq:36} the following estimate holds
\begin{equation}
\varepsilon_{i,n}
<
q_i^{2n+1},
\qquad
i=\overline{1,m}.
\label{eq:56}
\end{equation}

As noted in \cite{ref_24, ref_25}, for the sequences
$\psi_i(k)=\dfrac{q_i^k}{k}$ of the Neumann kernels
$N_{q_i,\beta}^{(i)}$ of the form \eqref{eq:52},
for the quantities $\varepsilon_{i,n}$
defined in \eqref{eq:36}, the following estimates hold
\begin{equation}
\varepsilon_{i,n}<\frac{q_i}{n},
\qquad i=\overline{1,m},
\quad n\in\mathbb{N}.
\label{eq:57}
\end{equation}

Hence, for the kernels $K$ represented
by nontrivial linear combinations
\eqref{eq:24} of kernels of the form \eqref{eq:50}, \eqref{eq:51} or \eqref{eq:52}
(having the same phase shifts),
under condition \eqref{eq:26}, Theorems 1 and 2
make it possible to guarantee the inclusion
$K\in N_n^*$ for all numbers $n$,
starting from a certain index $n_0$
(depending on $m$, the set
$\{\alpha_i\}_{i=1}^{m}$ and the sets of
sequences of Fourier coefficients
for the corresponding kernels \eqref{eq:50}, \eqref{eq:51} and \eqref{eq:52})
and, as a consequence, for the indicated numbers $n$
to write the exact values of the best approximations
$
E_n(K*U_\infty^0)_C
\quad\text{and}\quad
E_n(K*U_1^0)_L.
$

In this case, condition  \eqref{eq:46} and estimates
\eqref{eq:44}, \eqref{eq:53}, \eqref{eq:54}, \eqref{eq:55},  \eqref{eq:56} and \eqref{eq:57}  make it possible
to calculate explicitly the indicated
number $n_0$ in each specific
situation under consideration.

As noted earlier, when the role of the kernels $K$
was played by nontrivial linear combinations
of Poisson kernels of the form  \eqref{eq:11}, the problem of
the exact values of the quantities
$E_n(P_{m,\beta}^{\bar{\alpha},\bar{q}}
*U_\infty^0)_C$
and
${E_n(P_{m,\beta}^{\bar{\alpha},\bar{q}}
*U_1^0)_L}$
for all $\beta\in\mathbb{R}$, $m\in\mathbb{N}$ and all $n$,
starting from a certain index $n_0$,
was completely solved in \cite{ref_2}.

For $\beta\in\mathbb{Z}$, as follows
from Theorem 2 of the paper \cite{ref_2}, under condition   \eqref{eq:26}, for the indicated $n$ 
the following equalities hold

\begin{align}
&E_n\left(
P_{m,\beta}^{\bar{\alpha},\bar{q}}
*U_\infty^0
\right)_C
=
E_n\left(
P_{m,\beta}^{\bar{\alpha},\bar{q}}
*U_1^0
\right)_L
=
\frac{1}{\pi}
E_n\left(
P_{m,\beta}^{\bar{\alpha},\bar{q}}
\right)_L
=
\left\|
P_{m,\beta}^{\bar{\alpha},\bar{q}}
*\operatorname{sign}\sin n(\cdot)
\right\|_C
\nonumber\\
&=
\begin{cases}
\displaystyle
\frac{4}{\pi}
\left|
\sum_{i=1}^{m}\alpha_i
\operatorname{arctg}q_i^n
\right|,
&
\beta=2\nu,\quad \nu\in\mathbb{Z},
\\[2ex]
\displaystyle
\frac{2}{\pi}
\left|
\sum_{i=1}^{m}\alpha_i
\ln\frac{1+q_i^n}{1-q_i^n}
\right|,
&
\beta=2\nu-1,\quad \nu\in\mathbb{Z}.
\end{cases}
\label{eq:58}
\end{align}

As applications of Theorem 2, we give
analogues of formula  \eqref{eq:58} for the convolution classes
generated by nontrivial
linear combinations of $m$ different biharmonic
Poisson kernels

\begin{align}
P_{2,m,\beta}^{\bar{\alpha},\bar{q}}(t)
&=
\sum_{i=1}^{m}\alpha_i
\sum_{k=1}^{\infty}
\left(
1+\frac{1}{2}(1-q_i^2)k
\right)
q_i^k
\cos\left(kt-\frac{\beta\pi}{2}\right),
\nonumber\\
&\hspace{1cm}
\beta\in\mathbb{Z},\quad
\alpha_i\in\mathbb{R}\setminus\{0\},
\quad q_i\in(0,1),\quad m\in\mathbb{N},
\label{eq:59}
\end{align}

and by nontrivial linear combinations of $m$ different
triharmonic Poisson kernels

\begin{align}
P_{3,m,\beta}^{\bar{\alpha},\bar{q}}(t)
&=
\sum_{i=1}^{m}\alpha_i
\sum_{k=1}^{\infty}
\left(
1+
\frac{1}{4}(3-q_i^2)
(1-q_i^2)k+
\frac{1}{8}
((1-q_i^2)^2 k^2
\right)
q_i^k
\cos\left(kt-\frac{\beta\pi}{2}\right),
\nonumber\\
&\hspace{1cm}
\beta\in\mathbb{Z},\quad
\alpha_i\in\mathbb{R}\setminus\{0\},
\quad q_i\in(0,1),\quad m\in\mathbb{N}.
\label{eq:60}
\end{align}

\textbf{Corollary 1.}
{\it
Under condition \eqref{eq:26}, for the
kernel $P_{2,m,\beta}^{\bar{\alpha},\bar{q}}(t)$
of the form \eqref{eq:59} there exists a number $n_0$
starting from which the following equalities hold}

\begin{align}
&E_n\left(
P_{2,m,\beta}^{\bar{\alpha},\bar{q}}
*U_\infty^0
\right)_C
=
E_n\left(
P_{2,m,\beta}^{\bar{\alpha},\bar{q}}
*U_1^0
\right)_L
=
\frac{1}{\pi}
E_n\left(
P_{2,m,\beta}^{\bar{\alpha},\bar{q}}
\right)_L
\nonumber\\
&=
\begin{cases}
\displaystyle
\frac{4}{\pi}
\left|
\sum_{i=1}^{m}\alpha_i
\left(
\operatorname{arctg}q_i^n
+
\frac{n(1-q_i^2)}{2}
\frac{q_i^n}{1+q_i^{2n}}
\right)
\right|,
&
\beta=2\nu,\quad \nu\in\mathbb{Z},
\\[3ex]
\displaystyle
\frac{4}{\pi}
\left|
\sum_{i=1}^{m}\alpha_i
\left(
\frac{1}{2}\ln
\frac{1+q_i^n}{1-q_i^n}
+
\frac{n(1-q_i^2)}{2}
\frac{q_i^n}{1-q_i^{2n}}
\right)
\right|,
&
\beta=2\nu+1,\quad \nu\in\mathbb{Z}.
\end{cases}
\label{eq:61}
\end{align}

To verify the validity of equalities \eqref{eq:61} ,
one should use equalities \eqref{eq:49} of Theorem 2
and the following relations
(see formulas 1.643.1 and 1.513.2 from \cite{ref_26}):

\begin{align*}
&\sum_{i=1}^{m}\alpha_i
\sum_{k=0}^{\infty}(-1)^k
\frac{\psi_{2,i}((2k+1)n)}{2k+1}
=
\sum_{i=1}^{m}\alpha_i
\sum_{k=0}^{\infty}
\frac{(-1)^k}{2k+1}
\left(
1+\frac{1}{2}(1-q_i^2)(2k+1)n
\right)q_i^{(2k+1)n}
\\
=&
\sum_{i=1}^{m}\alpha_i
\left(
\operatorname{arctg}q_i^n
+
\frac{(1-q_i^2)n}{2}
\frac{q_i^n}{1+q_i^{2n}}
\right),
\qquad q_i\in(0,1);
\end{align*}

\begin{align*}
&\sum_{i=1}^{m}\alpha_i
\sum_{k=0}^{\infty}
\frac{\psi_{2,i}((2k+1)n)}{2k+1}
=
\sum_{i=1}^{m}\alpha_i
\sum_{k=0}^{\infty}
\frac{1}{2k+1}
\left(
1+\frac{1}{2}(1-q_i^2)(2k+1)n
\right)q_i^{(2k+1)n}
\\
=&
\sum_{i=1}^{m}\alpha_i
\left(
\frac{1}{2}\ln
\frac{1+q_i^n}{1-q_i^n}
+
\frac{(1-q_i^2)n}{2}
\frac{q_i^n}{1-q_i^{2n}}
\right),
\qquad q_i\in(0,1).
\end{align*}

{\bf Corollary 2.} 
{\it Under condition \eqref{eq:26}, for the
kernel $P_{3,m,\beta}^{\bar{\alpha},\bar{q}}(t)$
of the form \eqref{eq:60} there exists a number $n_0$
starting from which the following equalities hold
}
\begin{align*}
&E_n\left(
P_{3,m,\beta}^{\bar{\alpha},\bar{q}}
*U_\infty^0
\right)_C
=
E_n\left(
P_{3,m,\beta}^{\bar{\alpha},\bar{q}}
*U_1^0
\right)_L
=
\frac{1}{\pi}
E_n\left(
P_{3,m,\beta}^{\bar{\alpha},\bar{q}}
\right)_L
\end{align*}

\begin{align}
&=
\begin{cases}
\displaystyle
\frac{4}{\pi}
\left|
\sum_{i=1}^{m}\alpha_i
\left(
\operatorname{arctg}q_i^n
+
\frac{(1-q_i^2)(3-q_i^2)n}{4}
\frac{q_i^n}{1+q_i^{2n}}
+
\frac{(1-q_i^2)^2n^2}{8}
\frac{q_i^n(1-q_i^{2n})}
{(1+q_i^{2n})^2}
\right)
\right|,
\\
\hfill \beta=2\nu,\quad \nu\in\mathbb Z,
\\[2ex]
\displaystyle
\frac{4}{\pi}
\left|
\sum_{i=1}^{m}\alpha_i
\left(
\frac{1}{2}\ln
\frac{1+q_i^n}{1-q_i^n}
+
\frac{(1-q_i^2)(3-q_i^2)n}{4}
\frac{q_i^n}{1-q_i^{2n}}
+
\frac{(1-q_i^2)^2n^2}{8}
\frac{q_i^n(1+q_i^{2n})}
{(1-q_i^{2n})^2}
\right)
\right|,
\\
\hfill \beta=2\nu+1,\quad \nu\in\mathbb Z.
\end{cases}
\label{eq:62}
\end{align}

To verify the validity of equalities \eqref{eq:62},
it suffices to use equalities \eqref{eq:49}
of Theorem~2 for

\begin{align*}
\psi_i(k)=\psi_{3,i}(k)
&=
q_i^k
\left(
1+\frac{1-q_i^2}{2}k
+\frac{(1-q_i^2)^2}{8}k(k+2)
\right)
\\
&=
q_i^k
\left(
1+
\frac{(1-q_i^2)(3-q_i^2)}{4}k
+
\frac{(1-q_i^2)^2}{8}k^2
\right).
\end{align*}

Indeed, in the indicated case
the following formulas hold

\begin{align}
&\sum_{i=1}^{m}\alpha_i
\sum_{k=0}^{\infty}
(-1)^k
\frac{\psi_{3,i}((2k+1)n)}{2k+1}
\nonumber\\
&=
\sum_{i=1}^{m}\alpha_i
\sum_{k=0}^{\infty}
\frac{(-1)^k}{2k+1}
\left(
1+
\frac{(1-q_i^2)(3-q_i^2)}{4}(2k+1)n
+
\frac{(1-q_i^2)^2}{8}(2k+1)^2n^2
\right)
q_i^{(2k+1)n}
\nonumber\\
&=
\sum_{i=1}^{m}\alpha_i
\left(
\operatorname{arctg}q_i^n
+
\frac{(1-q_i^2)(3-q_i^2)n}{4}
\frac{q_i^n}{1+q_i^{2n}}
+
\frac{(1-q_i^2)^2n^2}{8}
\frac{q_i^n(1-q_i^{2n})}
{(1+q_i^{2n})^2}
\right),
\label{eq:63}
\end{align}

\begin{align}
&\sum_{i=1}^{m}\alpha_i
\sum_{k=0}^{\infty}
\frac{\psi_{3,i}((2k+1)n)}{2k+1}
\nonumber\\
&=
\sum_{i=1}^{m}\alpha_i
\sum_{k=0}^{\infty}
\frac{1}{2k+1}
\left(
1+
\frac{(1-q_i^2)(3-q_i^2)}{4}(2k+1)n
+
\frac{(1-q_i^2)^2(2k+1)^2n^2}{8}
\right)
q_i^{(2k+1)n}
\nonumber\\
&=
\sum_{i=1}^{m}\alpha_i
\left(
\frac{1}{2}\ln
\frac{1+q_i^n}{1-q_i^n}
+
\frac{(1-q_i^2)(3-q_i^2)n}{4}
\frac{q_i^n}{1-q_i^{2n}}
+
\frac{(1-q_i^2)^2n^2}{8}
\frac{q_i^n(1+q_i^{2n})}
{(1-q_i^{2n})^2}
\right).
\label{eq:64}
\end{align}

Equalities \eqref{eq:62} follow from \eqref{eq:49}, \eqref{eq:63} and \eqref{eq:64}.

We note that studies of the approximative
properties of biharmonic and triharmonic
Poisson integrals on convolution classes
can be found, in particular, in the papers
\cite{ref_27, ref_28}, and in the bibliography therein.

\end{document}